\documentclass[11pt]{article}
\usepackage[a4paper,margin=2.6cm]{geometry}
\usepackage[T1]{fontenc}
\usepackage[utf8]{inputenc}
\usepackage{lmodern}
\usepackage{amssymb,amsmath,amsthm}
\usepackage{mathrsfs}
\usepackage{booktabs}
\usepackage{enumitem}
\usepackage{tikz}
\usepackage{cite}
\usepackage[hidelinks]{hyperref}

\newtheorem{theorem}{Theorem}[section]
\newtheorem{lemma}[theorem]{Lemma}
\newtheorem{corollary}[theorem]{Corollary}
\theoremstyle{definition}
\newtheorem{definition}[theorem]{Definition}
\newtheorem{remark}[theorem]{Remark}
\newtheorem{problem}{Problem}

\title{The Connectivity and Coloring of Coprime Graphs}
\author{Yu-Hsuan Hsieh\thanks{This paper is based in part on the first author's master's thesis~\cite{hsieh2024study}, written at National Tsing Hua University under the supervision of the second author. E-mail: \texttt{benny01237@gmail.com}} and Hung-Lin Fu\\[4pt]
\small Department of Applied Mathematics, National Yang Ming Chiao Tung University, Hsinchu, Taiwan}
\date{}

\begin{document}
\maketitle

\begin{abstract}
The coprime graph of order $n$, denoted by $\mathscr{P}_{n}$, is the graph whose vertex set is $\{1,2,\hdots,n\}$ and two vertices are adjacent if and only if they are relatively prime.
In this paper, we prove that the connectivity of $\mathscr{P}_{n}$ equals its minimum degree for every $n\geq 2$.
Furthermore, for $n\geq 4$, every minimum vertex cut is the neighborhood of a vertex of minimum degree.
The minimum degree is attained by the largest primorial not exceeding $n$, and this implies that $\kappa(\mathscr{P}_{n})\sim e^{-\gamma}n/\ln\ln n$, where $\gamma$ is Euler's constant.
As a consequence, a graph of order $n$ with large minimum degree has no prime labeling.
For colorings, we include a short proof that the chromatic number of $\mathscr{P}_{n}$ equals its clique number, and we show that $\mathscr{P}_{n}$ is of Class 1 if and only if $n\neq 3,5$ by a construction based on Room squares.


\end{abstract}

\section{Introduction}

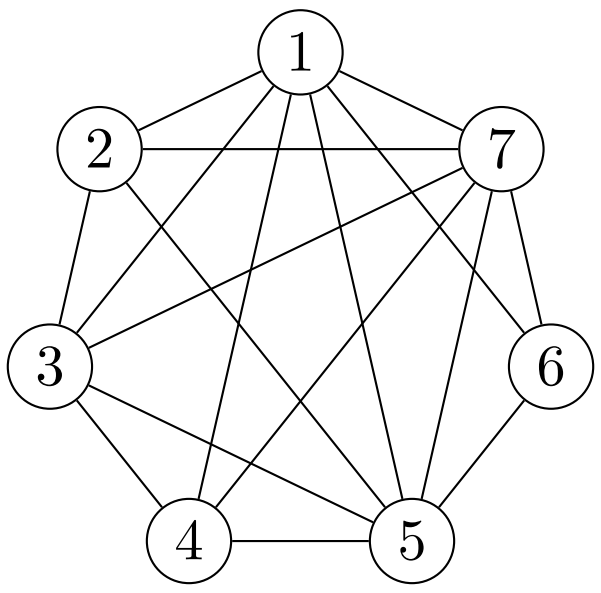
\begin{figure}[ht]
    \centering
    \begin{tikzpicture}[scale=1.7]
    \foreach \i in {1,...,7}{
        \node[circle,draw,inner sep=2.5pt](\i) at ({cos(90+(\i-1)*360/7)},{sin(90+(\i-1)*360/7)}){\i};
    }
    \foreach \k in {2,...,7}{
        \pgfmathtruncatemacro{\m}{\k-1}
        \foreach \j in {1,...,\m}{
            \pgfmathtruncatemacro{\g}{gcd(\k,\j)}
            \ifnum \g=1 \draw(\k)--(\j); \fi
        }
    }
    \end{tikzpicture}
    \caption{The coprime graph $\mathscr{P}_{7}$}
    \label{P7}
\end{figure}

The coprime graph of order $n$, denoted by $\mathscr{P}_{n}$, is the graph with vertex set $[1,n]=\{1,2,\hdots,n\}$ in which two distinct vertices $i$ and $j$ are adjacent if and only if $\gcd(i,j)=1$.
Figure~\ref{P7} shows the coprime graph $\mathscr{P}_{7}$.

Coprime graphs have been studied from several points of view.
For example, Erd\H{o}s and G. N. S\'{a}rk\"{o}zy~\cite{erdos1997cycles} studied cycles in the subgraphs induced by large subsets of $[1,n]$, and Ahlswede and Khachatrian~\cite{ahlswede1995maximal} studied sets of integers without $k+1$ pairwise coprime elements.

Another motivation comes from graph labeling.
A prime labeling of a graph $G$ of order $n$ is a bijection $\phi$ from $V(G)$ onto $[1,n]$ such that $\gcd(\phi(u),\phi(v))=1$ for every edge $uv\in E(G)$.
A graph is said to be prime if it has a prime labeling.
The study of prime labelings goes back to Entringer, and the first paper on this topic is due to Tout, Dabboucy and Howalla~\cite{tout1982prime}.
By definition, a graph of order $n$ is prime if and only if it is a spanning subgraph of $\mathscr{P}_{n}$.
Hence, the more we learn from the structure of $\mathscr{P}_{n}$, the better we know about prime labelings.
Entringer conjectured that every tree is prime.
Fu and Huang~\cite{fu1994prime} verified the conjecture for trees of small order, and Haxell, Pikhurko and Taraz~\cite{haxell2011primality} proved it for all sufficiently large trees.
Recently, Ho~\cite{ho2026prime} announced a proof for all trees in a preprint.
For 2-regular graphs, Tout, Dabboucy and Howalla conjectured that a union of cycles is prime if and only if at most one of the cycles is of odd order.
This conjecture was settled by Bani Mostafa A. and Ghorbani~\cite{ghorbani2021hamiltonicity}.
We refer to the survey of Gallian~\cite{gallian2018dynamic} for more results.

In this paper, we focus on the connectivity of $\mathscr{P}_{n}$.
Let $p_{1}=2$, $p_{2}=3,\hdots$ denote the primes in order.
For a prime $p_{s}$, the primorial $p_{s}\#$ is the product $\prod_{i=1}^{s}p_{i}$.
It was shown in~\cite{hsieh2024study} that the minimum degree of $\mathscr{P}_{n}$ is attained by the largest primorial not exceeding $n$.
Since the connectivity is at most the minimum degree, this gives an upper bound on $\kappa(\mathscr{P}_{n})$.
The same upper bound was also obtained by Banerjee~\cite[Theorem 3.10]{banerjee2026structural}, where equality is not discussed.
The question whether equality holds was raised as a conjecture in~\cite{hsieh2024study}.
The main result of this paper is an affirmative answer.

We remark that there are results on the connectivity of some related graphs.
Collins, Hobbs and Marr~\cite{collins2003relatively} studied the connectivity of the relatively-prime graph on $[1,n]$.
In their definition, two vertices $i<j$ are adjacent if and only if $\gcd(i+1,j)=1$ or $i+1=j$, so it is different from $\mathscr{P}_{n}$.
For the comaximal graph of $\mathbb{Z}_{n}$, see~\cite{rather2026vertex}.

\begin{theorem}\label{main}
    For any integer $n\geq 2$, the connectivity $\kappa(\mathscr{P}_{n})$ of the coprime graph $\mathscr{P}_{n}$ equals the minimum degree $\delta(\mathscr{P}_{n})$.
    Moreover, if $n\geq 4$, then every minimum vertex cut of $\mathscr{P}_{n}$ is the neighborhood $N(v)$ of some vertex $v$ of minimum degree.
\end{theorem}

The idea of the proof is as follows.
Suppose that a vertex cut $S$ separates $A$ from $B$ and neither $A$ nor $B$ is an independent set.
By choosing an edge in each of $A$ and $B$, we find a small set $L$ of primes such that every integer in $[1,n]$ divided by at most one prime in $L$ is forced to be in $S$.
Then, the problem is reduced to counting integers, and we show that there are more such integers than $\delta(\mathscr{P}_{n})$.
The counting is elementary, except that we use a theorem of Rosser on the size of the $i$-th prime and verify the case $n<510510$ by computer.

This paper is organized as follows.
In Section~\ref{sec:pre}, we introduce the notation.
In Section~\ref{sec:mindeg}, we give a lemma on replacing primes and determine the minimum degree.
Theorem~\ref{main} is proved in Section~\ref{sec:conn}, and some consequences are given in Section~\ref{sec:cons}.
In Section~\ref{sec:color}, we consider vertex-colorings and edge-colorings of $\mathscr{P}_{n}$.

\section{Preliminaries}\label{sec:pre}

\subsection{Notation of Graph Theory}

Let $G$ be a simple graph.
The vertex set and the edge set of $G$ are denoted by $V(G)$ and $E(G)$, respectively, and $\|G\|=\vert E(G)\vert$ is the size of $G$.
For a vertex $v\in V(G)$, the neighborhood $N(v)$ is the set of all vertices adjacent to $v$, and $\deg(v)=\vert N(v)\vert$ is the degree of $v$.
The maximum and minimum degree of $G$ are denoted by $\Delta(G)$ and $\delta(G)$ respectively.
A vertex cut $S$ is a subset of $V(G)$ such that $G-S$ is either disconnected or a single vertex.
The connectivity $\kappa(G)$ is the minimum order among all vertex cuts, and the edge-connectivity $\kappa'(G)$ is the minimum number of edges whose deletion makes $G$ disconnected.
It is well known that $\kappa(G)\leq\kappa'(G)\leq\delta(G)$.
We say that $G$ is $k$-connected if $\kappa(G)\geq k$.

The clique number, the chromatic number and the chromatic index of $G$ are denoted by $\omega(G)$, $\chi(G)$ and $\chi'(G)$ respectively.
A graph $G$ is weakly-perfect if $\chi(G)=\omega(G)$, and perfect if every induced subgraph of $G$ is weakly-perfect.
By Vizing's theorem, $\chi'(G)$ is either $\Delta(G)$ or $\Delta(G)+1$.
We say that $G$ is of Class 1 in the former case and of Class 2 in the latter case.

\subsection{Two Families of Sets}

Throughout this paper, for a given integer $n\geq 2$, let $s$ be the positive integer such that $p_{s}\#\leq n<p_{s+1}\#$.
Since $p_{s+1}\#$ is the least positive integer with $s+1$ distinct prime factors, every integer in $[1,n]$ has at most $s$ distinct prime factors.

\begin{definition}
    Let $L$ be a finite set of primes and $x\geq 0$ be a real number.
    We define two sets of positive integers by
    \begin{equation*}
    \begin{split}
        \Psi_{L}(x)&=\{m\leq x\, :\, m\textit{ is divided by no prime in }L\}\textit{, and}\\
        \Lambda_{L}(x)&=\{m\leq x\, :\, m\textit{ is divided by at most one prime in }L\}.
    \end{split}
    \end{equation*}
    Their sizes are denoted by $\psi_{L}(x)=\vert\Psi_{L}(x)\vert$ and $\lambda_{L}(x)=\vert\Lambda_{L}(x)\vert$.
    If $L=\{p_{1},\hdots,p_{t}\}$, then we write $\Psi_{t}(x)$, $\Lambda_{t}(x)$, $\psi_{t}(x)$ and $\lambda_{t}(x)$ instead.
\end{definition}

That is, $\Psi_{t}(x)$ is the set of all positive integers $m\leq x$ with $\gcd(m,p_{t}\#)=1$.
If $L\subseteq L'$, then the condition given by $L'$ is stronger than the one given by $L$.
Hence,
\begin{equation}\label{mono}
    L\subseteq L'\Longrightarrow \Psi_{L'}(x)\subseteq\Psi_{L}(x)\text{ and }\Lambda_{L'}(x)\subseteq\Lambda_{L}(x).
\end{equation}
In particular, both $\psi_{t}(x)$ and $\lambda_{t}(x)$ are non-increasing in $t$.

These sets are related to $\mathscr{P}_{n}$ in the following way.
Let $v\geq 2$ be a vertex of $\mathscr{P}_{n}$ and $L$ be the set of all prime factors of $v$.
Then a vertex is adjacent to $v$ if and only if it is divided by no prime in $L$.
Thus,
\begin{equation}\label{nbhd}
    N(v)=\Psi_{L}(n)\text{ and }\deg(v)=\psi_{L}(n).
\end{equation}
For $v=p_{s}\#$, we have $N(p_{s}\#)=\Psi_{s}(n)$ and $\deg(p_{s}\#)=\psi_{s}(n)$.

\section{Minimum Degree}\label{sec:mindeg}

The maximum degree of $\mathscr{P}_{n}$ is clearly $\deg(1)=n-1$.
Unlike the maximum degree, the minimum degree is not obvious.
We first show that the sizes of $\Psi_{L}(n)$ and $\Lambda_{L}(n)$ do not increase if a prime in $L$ is replaced by a smaller one.
The idea of replacing a prime by a smaller one was also used by Ahlswede and Khachatrian~\cite{ahlswede1995maximal}, who applied such an operation, called left pushing, to sets of integers without $k+1$ pairwise coprime elements.

\begin{lemma}\label{replace}
    Let $L$ be a finite set of primes, and let $p<q$ be primes such that $p\not\in L$ and $q\in L$.
    Set $L'=(L\setminus\{q\})\bigcup\{p\}$.
    Then $\psi_{L'}(n)\leq\psi_{L}(n)$ and $\lambda_{L'}(n)\leq\lambda_{L}(n)$.
\end{lemma}
\begin{proof}
    Let $R=L\setminus\{q\}$, then $L=R\bigcup\{q\}$ and $L'=R\bigcup\{p\}$.
    We first consider $\lambda$.
    Let $U$ be the set of all positive integers which are divided by exactly one prime in $R$ and by neither $p$ nor $q$.
    We claim that
    \begin{equation}\label{diff1}
        \Lambda_{L'}(n)\setminus\Lambda_{L}(n)=\{q^{l}\cdot u\leq n\, :\, l\geq 1,\, u\in U\}
    \end{equation}
    and
    \begin{equation}\label{diff2}
        \Lambda_{L}(n)\setminus\Lambda_{L'}(n)=\{p^{l}\cdot u\leq n\, :\, l\geq 1,\, u\in U\}.
    \end{equation}
    Let $m\in\Lambda_{L'}(n)\setminus\Lambda_{L}(n)$.
    Since $R\subseteq L'$, $m$ is divided by at most one prime in $R$.
    On the other hand, $m$ is divided by at least two primes in $L=R\bigcup\{q\}$.
    This implies that $m$ is divided by $q$ and by exactly one prime in $R$.
    Since $m\in\Lambda_{L'}(n)$ is already divided by a prime in $R$, we have $p\nmid m$.
    So, $m=q^{l}\cdot u$ for some $l\geq 1$ and $u\in U$.
    Conversely, every integer $q^{l}\cdot u\leq n$ with $l\geq 1$ and $u\in U$ is divided by exactly one prime in $L'$ and exactly two primes in $L$.
    This proves~(\ref{diff1}), and~(\ref{diff2}) follows by interchanging $p$ and $q$.

    Define a function $\eta$ from $\Lambda_{L'}(n)\setminus\Lambda_{L}(n)$ to $\Lambda_{L}(n)\setminus\Lambda_{L'}(n)$ by $\eta(q^{l}\cdot u)=p^{l}\cdot u$.
    Since $p^{l}\cdot u<q^{l}\cdot u\leq n$, $\eta$ is well-defined.
    Moreover, $l$ and $u$ are determined by $p^{l}\cdot u$, so $\eta$ is 1-1.
    Hence, $\vert\Lambda_{L'}(n)\setminus\Lambda_{L}(n)\vert\leq\vert\Lambda_{L}(n)\setminus\Lambda_{L'}(n)\vert$, which implies $\lambda_{L'}(n)\leq\lambda_{L}(n)$.

    For $\psi$, let $W$ be the set of all positive integers which are divided by no prime in $R\bigcup\{p,q\}$.
    In the same way, we have
    \begin{equation*}
    \begin{split}
        \Psi_{L'}(n)\setminus\Psi_{L}(n)&=\{q^{l}\cdot u\leq n\, :\, l\geq 1,\, u\in W\}\text{, and}\\
        \Psi_{L}(n)\setminus\Psi_{L'}(n)&=\{p^{l}\cdot u\leq n\, :\, l\geq 1,\, u\in W\}.
    \end{split}
    \end{equation*}
    The same function $\eta$ shows that $\psi_{L'}(n)\leq\psi_{L}(n)$.
\end{proof}

\begin{lemma}\label{compress}
    If $L$ is a set of $t$ primes, then $\psi_{L}(n)\geq\psi_{t}(n)$ and $\lambda_{L}(n)\geq\lambda_{t}(n)$.
\end{lemma}
\begin{proof}
    If $L\neq\{p_{1},\hdots,p_{t}\}$, then there exist a prime $p\in\{p_{1},\hdots,p_{t}\}$ not in $L$ and a prime $q\in L$ with $q>p_{t}\geq p$.
    Replace $q$ by $p$.
    By Lemma~\ref{replace}, neither $\psi_{L}(n)$ nor $\lambda_{L}(n)$ increases, and the new set contains one more prime in $\{p_{1},\hdots,p_{t}\}$.
    Repeat the process at most $t$ times, we obtain $\{p_{1},\hdots,p_{t}\}$.
\end{proof}

\begin{theorem}\label{mindeg}
    For any coprime graph $\mathscr{P}_{n}$ with $n\geq 2$, we have
    \begin{equation*}
        \delta(\mathscr{P}_{n})=\deg(p_{s}\#)=\psi_{s}(n),
    \end{equation*}
    where $p_{s}\#$ is the primorial such that $p_{s}\#\leq n<p_{s+1}\#$.
\end{theorem}
\begin{proof}
    It suffices to show that $\deg(v)\geq\psi_{s}(n)$ for every vertex $v$.
    Since $2\not\in\Psi_{s}(n)$, we have $\deg(1)=n-1\geq\psi_{s}(n)$.
    Let $v\geq 2$ and $L$ be the set of all prime factors of $v$.
    Then $t=\vert L\vert\leq s$.
    By~(\ref{nbhd}), Lemma~\ref{compress} and~(\ref{mono}), $\deg(v)=\psi_{L}(n)\geq\psi_{t}(n)\geq\psi_{s}(n)$.
\end{proof}

The number $\psi_{s}(n)$ can be estimated by the Principle of Inclusion and Exclusion.
Let $\phi$ be Euler's totient function and $\mu$ be the M\"{o}bius function.
For a positive integer $t$, set
\begin{equation*}
    d_{t}=\frac{\phi(p_{t}\#)}{p_{t}\#}=\prod_{i=1}^{t}\left(1-\frac{1}{p_{i}}\right)=\sum_{d\vert p_{t}\#}\frac{\mu(d)}{d},
\end{equation*}
where the last equality can be found in~\cite{hardy1979introduction}.

\begin{lemma}\label{sieve}
    For any positive integer $t$ and real number $x\geq 0$, $\vert\psi_{t}(x)-d_{t}x\vert\leq 2^{t}$.
\end{lemma}
\begin{proof}
    By the Principle of Inclusion and Exclusion, $\psi_{t}(x)=\sum_{d\vert p_{t}\#}\mu(d)\left\lfloor\frac{x}{d}\right\rfloor$.
    If we replace each $\left\lfloor\frac{x}{d}\right\rfloor$ by $\frac{x}{d}$, then the sum becomes $d_{t}x$.
    Since $p_{t}\#$ has $2^{t}$ divisors and each term is changed by less than 1 in absolute value, the result follows.
\end{proof}

\section{Connectivity}\label{sec:conn}

In this section, we prove Theorem~\ref{main}.

\subsection{Integers Forced into a Vertex Cut}

The following lemma is the key to the proof.

\begin{lemma}\label{forced}
    Let $S$ be a vertex cut of $\mathscr{P}_{n}$ such that $\mathscr{P}_{n}-S$ is disconnected.
    Let $A$ be the vertex set of a component of $\mathscr{P}_{n}-S$ and $B=[1,n]\setminus(S\bigcup A)$.
    If neither $A$ nor $B$ is an independent set, then $s\geq 2$ and there exists a set $L$ of at most $4s-4$ primes such that $\Lambda_{L}(n)\subseteq S$.
\end{lemma}
\begin{proof}
    Since $A$ and $B$ are not independent sets, there exist $a,a'\in A$ and $b,b'\in B$ such that $\gcd(a,a')=\gcd(b,b')=1$.
    Let $L$ be the set of all primes dividing $aa'bb'$.

    We first show that $\Lambda_{L}(n)\subseteq S$.
    Let $m\in\Lambda_{L}(n)$.
    Then $m$ is divided by at most one prime in $L$.
    Since $\gcd(a,a')=\gcd(b,b')=1$, such a prime divides at most one of $a,a'$ and at most one of $b,b'$.
    Thus, $m$ is coprime to some $a^{*}\in\{a,a'\}$ and to some $b^{*}\in\{b,b'\}$.
    If $m\in A$, then $m$ and $b^{*}\in B$ are adjacent.
    If $m\in B$, then $m$ and $a^{*}\in A$ are adjacent.
    Both cases are impossible, since there is no edge between $A$ and $B$.
    Hence, $m\in S$.

    Next, we estimate the size of $L$.
    Since there is no edge between $A$ and $B$, each of the pairs $(a,b)$, $(a,b')$, $(a',b)$ and $(a',b')$ has a common prime factor.
    Choose one common prime factor for each pair.
    These four primes are distinct, because $\gcd(a,a')=\gcd(b,b')=1$.
    Now, each of $a,a',b,b'$ has at most $s$ distinct prime factors, so the sum of the numbers of their prime factors is at most $4s$.
    In this sum, each of the four chosen primes is counted at least twice.
    Therefore, $\vert L\vert\leq 4s-4$.
    Finally, $a$ is divided by two of the chosen primes, which implies $s\geq 2$.
\end{proof}

For example, in $\mathscr{P}_{100}$, suppose that $66,35\in A$ and $10,21\in B$.
Then $L=\{2,3,5,7,11\}$, and every integer in $[1,100]$ divided by at most one of these five primes must be in $S$.

\subsection{A Counting Inequality}

By Lemma~\ref{forced} and Lemma~\ref{compress}, it remains to compare $\lambda_{4s-4}(n)$ with $\psi_{s}(n)$.

\begin{lemma}\label{count}
    Let $n\geq 6$ and $p_{s}\#\leq n<p_{s+1}\#$.
    Then $\lambda_{4s-4}(n)>\psi_{s}(n)$.
\end{lemma}
\begin{proof}
    Let $k=4s-4$.
    \begin{enumerate}[leftmargin=0pt,labelwidth=0pt,labelsep=0.4em,itemindent=!,align=left]
        \item[Case 1:] $2\leq s\leq 6$.

        In this case, $6\leq n<510510$.
        The inequality was verified by computer for every such $n$ with the program in the Appendix.
        The minimum of $\lambda_{k}(n)-\psi_{s}(n)$ for each $s$ is listed in Table~\ref{tab}.

        \item[Case 2:] $s\geq 7$.

        We first give a lower bound on $\psi_{k}(x)$.
        Since $s\leq k$, $\Psi_{k}(x)\subseteq\Psi_{s}(x)$.
        An integer $m\in\Psi_{s}(x)$ is not in $\Psi_{k}(x)$ if and only if $p_{i}\vert m$ for some $s<i\leq k$.
        In this situation, $m=p_{i}\cdot u$ with $u\in\Psi_{s}(\frac{x}{p_{i}})$.
        Thus,
        \begin{equation*}
            \Psi_{s}(x)\setminus\Psi_{k}(x)=\bigcup_{i=s+1}^{k}\left\{p_{i}\cdot u\, :\, u\in\Psi_{s}\left(\frac{x}{p_{i}}\right)\right\}.
        \end{equation*}
        The sets on the right-hand side may overlap, so $\psi_{s}(x)-\psi_{k}(x)\leq\sum_{i=s+1}^{k}\psi_{s}(\frac{x}{p_{i}})$.
        Let $\sigma=\sum_{i=s+1}^{k}\frac{1}{p_{i}}$.
        Applying Lemma~\ref{sieve} to $\psi_{s}(x)$ and to each of the $3s-4$ terms in the sum, we have
        \begin{equation}\label{lower}
            \psi_{k}(x)\geq\psi_{s}(x)-\sum_{i=s+1}^{k}\psi_{s}\left(\frac{x}{p_{i}}\right)\geq(1-\sigma)d_{s}x-(3s-3)2^{s}.
        \end{equation}
        By a theorem of Rosser~\cite{rosser1939nth}, $p_{i}>i\ln i$ for $i\geq 1$.
        Then
        \begin{equation*}
            \sigma<\int_{s}^{4s}\frac{1}{x\ln x}dx=\ln\left(\frac{\ln 4s}{\ln s}\right)=\ln\left(1+\frac{\ln 4}{\ln s}\right).
        \end{equation*}
        The right-hand side is decreasing in $s$ and less than $0.538$ when $s=7$.
        Hence, $\sigma<0.538$ for all $s\geq 7$.

        Next, we give a lower bound on $\lambda_{k}(n)$.
        Let $T=\{1,2,3,4,5,7,8,9\}$.
        Every $r\in T$ is either 1 or a prime power.
        So, if $u\in\Psi_{k}(\frac{n}{r})$, then $r\cdot u\leq n$ is divided by at most one of $p_{1},\hdots,p_{k}$.
        That is,
        \begin{equation*}
            \bigcup_{r\in T}\left\{r\cdot u\, :\, u\in\Psi_{k}\left(\frac{n}{r}\right)\right\}\subseteq\Lambda_{k}(n).
        \end{equation*}
        Since $k\geq 24$, every such $u$ is divided by none of $2,3,5,7$.
        Thus, $r$ is determined by $r\cdot u$, and the sets on the left-hand side are disjoint.
        Since $\vert T\vert=8$ and $\sum_{r\in T}\frac{1}{r}>2.662$, by~(\ref{lower}) we have
        \begin{equation*}
            \lambda_{k}(n)\geq\sum_{r\in T}\psi_{k}\left(\frac{n}{r}\right)\geq 2.662(1-\sigma)d_{s}n-8(3s-3)2^{s}>1.229d_{s}n-24(s-1)2^{s}.
        \end{equation*}

        By Lemma~\ref{sieve}, $\psi_{s}(n)\leq d_{s}n+2^{s}$.
        Therefore, it suffices to show that
        \begin{equation}\label{final}
            0.229d_{s}n\geq\left(24(s-1)+1\right)2^{s}.
        \end{equation}
        Since $n\geq p_{s}\#$, $d_{s}n\geq\phi(p_{s}\#)=\prod_{i=1}^{s}(p_{i}-1)$.
        For $s=7$, $\phi(p_{7}\#)=92160$.
        The left-hand side of~(\ref{final}) is greater than 21000 and the right-hand side is $145\times 128=18560$.
        When $s$ is replaced by $s+1$, $\phi(p_{s}\#)$ is multiplied by $p_{s+1}-1\geq 18$.
        On the right-hand side of~(\ref{final}), $2^{s}$ is doubled and $24(s-1)+1$ becomes $24s+1<2\left(24(s-1)+1\right)$, so the right-hand side is multiplied by less than 4.
        By induction, $0.229\phi(p_{s}\#)$ is greater than the right-hand side of~(\ref{final}) for all $s\geq 7$.
        Hence, (\ref{final}) holds for all $s\geq 7$.\qedhere
    \end{enumerate}
\end{proof}

\begin{table}[ht]
    \centering
    \begin{tabular}{ccccc}
        \toprule
        $s$ & $4s-4$ & range of $n$ & minimum of $\lambda_{4s-4}(n)-\psi_{s}(n)$ & first attained at\\
        \midrule
        2 & 4 & $[6,29]$ & 3 & $n=6$\\
        3 & 8 & $[30,209]$ & 9 & $n=30$\\
        4 & 12 & $[210,2309]$ & 39 & $n=210$\\
        5 & 16 & $[2310,30029]$ & 632 & $n=2310$\\
        6 & 20 & $[30030,510509]$ & 7977 & $n=30030$\\
        \bottomrule
    \end{tabular}
    \caption{The case $2\leq s\leq 6$ of Lemma~\ref{count}}
    \label{tab}
\end{table}

\subsection{Proof of Theorem~\ref{main}}

\begin{proof}[Proof of Theorem~\ref{main}]
    For $n\leq 3$, $\mathscr{P}_{n}$ is a complete graph and $\kappa(\mathscr{P}_{n})=n-1=\delta(\mathscr{P}_{n})$.
    Let $n\geq 4$.
    Since $2$ and $4$ are not adjacent, $\delta(\mathscr{P}_{n})\leq n-2$.
    It is clear that $\kappa(\mathscr{P}_{n})\leq\delta(\mathscr{P}_{n})$.
    Let $S$ be a vertex cut of $\mathscr{P}_{n}$.
    If $\mathscr{P}_{n}-S$ is a single vertex, then $\vert S\vert=n-1>\delta(\mathscr{P}_{n})$.
    So, we may assume that $\mathscr{P}_{n}-S$ is disconnected.
    Let $A$ be the vertex set of a component of $\mathscr{P}_{n}-S$ and $B=[1,n]\setminus(S\bigcup A)$.
    \begin{enumerate}[leftmargin=0pt,labelwidth=0pt,labelsep=0.4em,itemindent=!,align=left]
        \item[Case 1:] At least one of $A$ and $B$ is an independent set.

        Let $v$ be a vertex in this independent set.
        Then $v$ is adjacent to no vertex in $A\bigcup B$.
        Thus, $N(v)\subseteq S$ and $\vert S\vert\geq\deg(v)\geq\delta(\mathscr{P}_{n})$.

        \item[Case 2:] Neither $A$ nor $B$ is an independent set.

        By Lemma~\ref{forced}, $s\geq 2$ and there exists a set $L$ of $t\leq 4s-4$ primes such that $\Lambda_{L}(n)\subseteq S$.
        In particular, $n\geq p_{2}\#=6$.
        By Lemma~\ref{compress}, (\ref{mono}), Lemma~\ref{count} and Theorem~\ref{mindeg},
        \begin{equation*}
            \vert S\vert\geq\lambda_{L}(n)\geq\lambda_{t}(n)\geq\lambda_{4s-4}(n)>\psi_{s}(n)=\delta(\mathscr{P}_{n}).
        \end{equation*}
    \end{enumerate}
    In both cases, $\vert S\vert\geq\delta(\mathscr{P}_{n})$.
    Therefore, $\kappa(\mathscr{P}_{n})=\delta(\mathscr{P}_{n})$.

    Now, suppose that $S$ is a minimum vertex cut, that is, $\vert S\vert=\delta(\mathscr{P}_{n})$.
    Then Case 2 is impossible.
    In Case 1, $N(v)\subseteq S$ and $\vert S\vert=\delta(\mathscr{P}_{n})\leq\deg(v)$ imply that $S=N(v)$ and $\deg(v)=\delta(\mathscr{P}_{n})$.
\end{proof}

\section{Consequences}\label{sec:cons}

Since $\kappa(G)\leq\kappa'(G)\leq\delta(G)$ for any graph $G$, the edge-connectivity is also determined.

\begin{corollary}
    For any coprime graph $\mathscr{P}_{n}$ with $n\geq 2$, $\kappa(\mathscr{P}_{n})=\kappa'(\mathscr{P}_{n})=\delta(\mathscr{P}_{n})=\psi_{s}(n)$.
\end{corollary}

By Lemma~\ref{sieve}, $\kappa(\mathscr{P}_{n})$ differs from $\frac{\phi(p_{s}\#)}{p_{s}\#}\cdot n$ by at most $2^{s}$.
Moreover, if $n$ is divided by $p_{s}\#$, then $\kappa(\mathscr{P}_{n})=\frac{\phi(p_{s}\#)}{p_{s}\#}\cdot n$.
In general, we have the following estimation.

\begin{corollary}\label{asym}
    $\kappa(\mathscr{P}_{n})=\delta(\mathscr{P}_{n})\sim\frac{e^{-\gamma}n}{\ln\ln n}$ as $n\rightarrow\infty$, where $\gamma$ is Euler's constant.
    In particular, for any positive integer $k$, $\mathscr{P}_{n}$ is $k$-connected for $n$ large enough.
\end{corollary}
\begin{proof}
    By the prime number theorem, $\ln(p_{s}\#)=\sum_{i=1}^{s}\ln p_{i}\sim p_{s}$ and $p_{s+1}\sim p_{s}$.
    Since $p_{s}\#\leq n<p_{s+1}\#$, we have $p_{s}\sim\ln n$ and $s\sim\frac{\ln n}{\ln\ln n}$.
    By Mertens' theorem~\cite{hardy1979introduction}, $d_{s}=\prod_{i=1}^{s}(1-\frac{1}{p_{i}})\sim\frac{e^{-\gamma}}{\ln p_{s}}\sim\frac{e^{-\gamma}}{\ln\ln n}$.
    On the other hand, $2^{s}=n^{o(1)}$.
    Hence, by Lemma~\ref{sieve}, $\psi_{s}(n)=d_{s}n+O(2^{s})\sim\frac{e^{-\gamma}n}{\ln\ln n}$.
\end{proof}

Next, we give a necessary condition for a graph to be prime.

\begin{corollary}\label{necess}
    Let $G$ be a graph of order $n\geq 2$.
    If $G$ is prime, then $\kappa(G)\leq\kappa'(G)\leq\delta(G)\leq\psi_{s}(n)$.
\end{corollary}
\begin{proof}
    If $G$ is prime, then $G$ is a spanning subgraph of $\mathscr{P}_{n}$.
    So, $\delta(G)\leq\delta(\mathscr{P}_{n})=\psi_{s}(n)$.
\end{proof}

A well-known necessary condition is that the independence number of a prime graph of order $n$ is at least $\lfloor\frac{n}{2}\rfloor$~\cite{fu1994prime}.
This only implies $\delta(G)\leq\lceil\frac{n}{2}\rceil$, since a vertex in an independent set of order $\lfloor\frac{n}{2}\rfloor$ has at most $\lceil\frac{n}{2}\rceil$ neighbors.
By Corollary~\ref{asym}, the bound in Corollary~\ref{necess} is $o(n)$.
For example, a prime graph of order $30$ has minimum degree at most $\psi_{3}(30)=8$.

\section{Colorings}\label{sec:color}

In this section, we consider vertex-colorings and edge-colorings of coprime graphs.
Let $\pi(n)$ be the number of primes in $[1,n]$.
The following result on the clique number and the chromatic number is known; see~\cite{hsieh2024study}, \cite[Theorem 3.6]{banerjee2026structural} and~\cite{du2026prime}.
We include a short proof for completeness.

\begin{theorem}
    Coprime graphs $\mathscr{P}_{n}$ are weakly-perfect.
    That is, $\chi(\mathscr{P}_{n})=\omega(\mathscr{P}_{n})=1+\pi(n)$.
\end{theorem}
\begin{proof}
    Clearly, $1$ and all primes in $[1,n]$ form a clique of order $1+\pi(n)$.
    So, $\chi(\mathscr{P}_{n})\geq\omega(\mathscr{P}_{n})\geq 1+\pi(n)$.
    Define a function $\rho$ on $[1,n]$ by $\rho(1)=1$ and $\rho(x)$ being the least prime factor of $x$ for $x\geq 2$.
    If $x$ and $y$ are adjacent, then $\gcd(x,y)=1$ implies that $\rho(x)\neq\rho(y)$.
    Thus, $\rho$ is a proper vertex-coloring with $1+\pi(n)$ colors.
    Hence, $\chi(\mathscr{P}_{n})\leq 1+\pi(n)$.
\end{proof}

\begin{remark}
    Although $\mathscr{P}_{n}$ is weakly-perfect, it is not perfect for $n\geq 35$.
    In fact, $\mathscr{P}_{n}$ contains the induced 5-cycle $(14,15,22,35,33)$.
    More generally, every graph $H$ is an induced subgraph of $\mathscr{P}_{n}$ for $n$ large enough.
    To see this, assign distinct primes to all the vertices and all the pairs of non-adjacent vertices of $H$, and label each vertex by the product of its own prime and the primes assigned to the pairs containing it.
    Then two vertices of $H$ are adjacent if and only if their labels are coprime.
    In terms of common factor graphs, in which two integers are adjacent if and only if they are not coprime, the problem of finding small initial segments containing given graphs as induced subgraphs was discussed by Eggleton~\cite{eggleton1987common}.
\end{remark}

For edge-colorings, we give a construction based on Room squares.
Let $X$ be a set of $m$ objects, where $m$ is even.
Recall that a Room square of order $m$ on $X$ places every 2-subset of $X$ in one cell of an $(m-1)\times(m-1)$ array, with at most one 2-subset in a cell, in such a way that the 2-subsets in any row, and also those in any column, form a partition of $X$.
Mullin and Wallis~\cite{mullin1975existence} showed that a Room square of order $m$ exists for every even $m\geq 8$.

\begin{lemma}\label{rainbow}
    For any even integer $m\geq 8$, there exists an $(m-1)$-edge-coloring of $K_{m}$ with a rainbow 1-factor, that is, a 1-factor in which all edges are of different colors.
\end{lemma}
\begin{proof}
    Take a Room square of order $m$ whose objects are the vertices of $K_{m}$.
    Each edge $xy$ of $K_{m}$ corresponds to the unique cell holding the pair $\{x,y\}$.
    Color the edge $xy$ with the $i$-th color if this cell is in the $i$-th row.
    Since each object appears exactly once in each row, this is an $(m-1)$-edge-coloring.
    Now, consider the edges corresponding to the pairs in a fixed column.
    Since each object appears exactly once in the column, these edges form a 1-factor.
    They are of different colors, because they are in different rows.
\end{proof}

We also need the following result of Plantholt for graphs of small order.

\begin{theorem}[Plantholt~\cite{plantholt1981chromatic}]\label{star}
    Let $G$ be a graph of order $2t+1$ with a vertex of degree $2t$.
    Then $G$ is of Class 1 if and only if $\|G\|\leq 2t^{2}$.
\end{theorem}

\begin{theorem}\label{class1}
    For $n\geq 2$, the coprime graph $\mathscr{P}_{n}$ is of Class 1, that is, $\chi'(\mathscr{P}_{n})=\Delta(\mathscr{P}_{n})=n-1$, if and only if $n\neq 3,5$.
\end{theorem}
\begin{proof}
    For even $n$, $\mathscr{P}_{n}$ is a spanning subgraph of $K_{n}$.
    Since $\chi'(K_{n})=n-1$ and $\Delta(\mathscr{P}_{n})=n-1$, an $(n-1)$-edge-coloring of $\mathscr{P}_{n}$ is obtained from the one of $K_{n}$ by deleting all the edges $ij$ with $\gcd(i,j)\neq 1$.

    For odd $n\geq 9$, let $n=2t+1$.
    By Lemma~\ref{rainbow}, there exists a $(2t-1)$-edge-coloring of $K_{2t}$ with a rainbow 1-factor $F=\{u_{i}v_{i}\, :\, 1\leq i\leq t\}$.
    Let $c_{i}$ be the color of $u_{i}v_{i}$.
    Construct a graph $G$ of order $n$ from $K_{2t}$ by adding a new vertex $\alpha$ and the edges $\alpha v_{i}$ for $1\leq i\leq t$.
    Color each edge $\alpha v_{i}$ with $c_{i}$, recolor all the edges in $F$ with a new color $c_{0}$, and keep the colors of the other edges.
    The edges incident with $\alpha$ are of different colors, since $F$ is rainbow.
    At each vertex $v_{i}$, the color $c_{i}$ was used only by the edge $u_{i}v_{i}$, which is now of color $c_{0}$.
    Since $F$ is a 1-factor, each vertex of $K_{2t}$ is incident with exactly one edge of color $c_{0}$.
    Thus, we have a $2t$-edge-coloring of $G$.

    Next, we show that $\mathscr{P}_{n}$ is a spanning subgraph of $G$.
    In $\mathscr{P}_{n}$, the degree of $6$ is
    \begin{equation*}
        \deg(6)=n-\left\lfloor\frac{n}{2}\right\rfloor-\left\lfloor\frac{n}{3}\right\rfloor+\left\lfloor\frac{n}{6}\right\rfloor=\left\lfloor\frac{2t}{3}\right\rfloor+1\leq t.
    \end{equation*}
    Relabel $\alpha$ by $6$, $\deg(6)$ vertices in $\{v_{1},\hdots,v_{t}\}$ by the integers in $N(6)$, and the other vertices by the remaining integers in $[1,n]$.
    Then every edge of $\mathscr{P}_{n}$ incident with $6$ is an edge of $G$.
    Every other edge of $\mathscr{P}_{n}$ is an edge of $K_{2t}$, and hence an edge of $G$.
    Therefore, $\chi'(\mathscr{P}_{n})\leq 2t=\Delta(\mathscr{P}_{n})$, and $\mathscr{P}_{n}$ is of Class 1.

    For $n=3,5,7$, the sizes of $\mathscr{P}_{n}$ are $3$, $9$ and $17$ respectively.
    Since $3>2\cdot 1^{2}$, $9>2\cdot 2^{2}$ and $17\leq 2\cdot 3^{2}$, by Theorem~\ref{star}, $\mathscr{P}_{3}$ and $\mathscr{P}_{5}$ are of Class 2 and $\mathscr{P}_{7}$ is of Class 1.
\end{proof}

\begin{remark}
    For odd $n=2t+1\geq 7$, Theorem~\ref{star} also implies that $\mathscr{P}_{n}$ is of Class 1.
    In fact, the $t$ even integers in $[1,n]$ are pairwise non-adjacent, so $\|\mathscr{P}_{n}\|\leq\binom{2t+1}{2}-\binom{t}{2}\leq 2t^{2}$.
    The proof above gives an explicit way to obtain an $(n-1)$-edge-coloring of $\mathscr{P}_{n}$ from a Room square for $n\geq 9$.
\end{remark}

\section{Concluding Remarks}

We have proved that the connectivity of the coprime graph $\mathscr{P}_{n}$ equals its minimum degree.
In the proof, Lemma~\ref{forced} uses only one edge in each of $A$ and $B$, and the inequality in Lemma~\ref{count} is far from being tight for large $n$.
It may be possible to avoid the verification by computer with a more careful estimation.

One may replace $[1,n]$ by any $n$ consecutive positive integers.
If $k$ is the least one among them, then the graph defined by coprimality on these integers is called the $k$-coprime graph of order $n$ in~\cite{ghorbani2021hamiltonicity}, where the Hamiltonian ones are determined.
In particular, $\mathscr{P}_{n}$ is the $1$-coprime graph of order $n$.
We verified by computer that the connectivity of the $k$-coprime graph of order $n$ equals its minimum degree for all $2\leq n\leq 22$ and $1\leq k<400$.
It is natural to ask the following question.

\begin{problem}
    Is it true that the connectivity of the $k$-coprime graph of order $n$ equals its minimum degree for all positive integers $k$ and $n$?
\end{problem}

\section*{Declaration of generative AI and AI-assisted technologies in the manuscript preparation process}
During the preparation of this work the authors used Claude (Opus 5.5, Anthropic) in order to develop the proof of Theorem~\ref{main}, write the programs for the computer verification, search the literature, and draft and edit the manuscript.
After using this tool, the authors reviewed and edited the content as needed and take full responsibility for the content of the published article.

\bibliographystyle{plain}
\bibliography{references}

\section*{Appendix: Program for Lemma~\ref{count}}

The following Python program verifies Case 1 of Lemma~\ref{count}.
For each $2\leq s\leq 6$, it prints $s$, $4s-4$, the range of $n$, and the minimum of $\lambda_{4s-4}(n)-\psi_{s}(n)$ together with the first $n$ attaining it.
Only integer arithmetic is used.

{\small
\begin{verbatim}
from math import prod
P = [0] + [q for q in range(2, 100) if all(q % r for r in range(2, q))]
for s in range(2, 7):
    lo, hi, k = prod(P[1:s+1]), prod(P[1:s+2]), 4*s - 4
    c, d = bytearray(hi), bytearray(hi)
    for i in range(1, k + 1):
        for m in range(P[i], hi, P[i]):
            c[m] += 1              # number of primes p_1,...,p_k dividing m
            if i <= s: d[m] = 1    # m is not coprime to p_s#
    lam = psi = 0; best = None
    for m in range(1, hi):
        lam += c[m] <= 1; psi += d[m] == 0
        if m >= lo: best = min(best or (lam - psi, m), (lam - psi, m))
    print(s, k, lo, hi - 1, best)
\end{verbatim}
}

\end{document}